\documentclass[10pt]{article}
\usepackage[colorlinks]{hyperref}
\usepackage{mathrsfs,amssymb,amsfonts}
\usepackage{amsmath,amssymb,latexsym,color}
\usepackage[mathscr]{eucal}
\usepackage[numbers,sort&compress]{natbib}
\usepackage{graphicx}
\usepackage{lipsum}
\def\thefootnote{\fnsymbol{footnote}}
\newtheorem{thm}{Theorem}[section]

\newtheorem{prop}[thm]{Proposition}
\newtheorem{lemma}[thm]{Lemma}

\newtheorem{example}[thm]{Example}
\newtheorem{problem}[thm]{Problem}
\newtheorem{remark}[thm]{Remark}

\newtheorem{Notation}[thm]{Notation}

\newtheorem{con}[thm]{Conjecture}

\newcommand{\proof}{{\it Proof.\quad}}
\newcommand{\qed}{\hfill\Box\medskip}
\renewcommand{\thefootnote}{\arabic{footnote}}

\begin{document}
\renewcommand{\abovewithdelims}[2]{\genfrac{[}{]}{0pt}{}{#1}{#2}}

\title{\bf On T\u arn\u auceanu's conjecture for cyclic subgroup graphs of finite groups}

\author{{Bin Zhang and Xuanlong Ma\footnote{Corresponding author}}
\medskip
\\
{\small\em School of Science, Xi'an Petroleum University, Xi'an 710065, P. R. China}
}
\date{}
\maketitle
\newcommand\blfootnote[1]{%
\begingroup
\renewcommand\thefootnote{}\footnote{#1}%
\addtocounter{footnote}{-1}%
\endgroup
}
\begin{abstract}
We show that among all finite groups of any given order, the cyclic group of that order has the minimum number of edges in its cyclic subgroup graph. We also classify all finite groups $G$
whose cyclic subgroup graph has the same number of edges as the cyclic subgroup graph of a cyclic group of order $|G|$. This gives an affirmative answer to a conjecture in [M.  T\u arn\u auceanu, On the number of edges of cyclic subgroup graphs of finite groups,
Arch. Math. 120 (2023), 349--353].


\end{abstract}
\blfootnote{E-mail addresses:
zhangbata@126.com (Bin Zhang), xuanlma@xsyu.edu.cn (Xuanlong Ma)}
\section{Introduction}
Graphs associated with groups offer a combinatorial framework for studying group structure and exploring the interplay between algebraic and graph-theoretic properties. The Cayley graph, a construction with a long history, is among the most familiar examples of this approach. Moreover, graphs arising from groups have been extensively studied because of their theoretical significance and applications in various fields; see, for example, \cite{K,Ke}. A survey on graphs defined on groups can be found in \cite{Cam}.

Every graph considered in this paper is simple, which is an undirected graph without loops and multiple edges.
Let $\Gamma$ be a graph.
Then $V(\Gamma)$ and $E(\Gamma)$ denote
the vertex set and edge set of $\Gamma$, respectively.
Given a finite group $G$,
the {\it subgroup graph} of $G$, denoted by $\mathcal{L}(G)$, is the graph whose vertices are the
subgroups of $G$, and two distinct vertices $H_1$ and $H_2$ are adjacent in $\mathcal{L}(G)$ if
and only if either $H_1\le H_2$ and there is no subgroup $K$  such that $H_1<K<H_2$, or $H_2\le H_1$ and there is no subgroup $K$ such that $H_2<K< H_1$.
This definition of $\mathcal{L}(G)$ can be traced back to Schmidt's paper \cite{Sch}.
Bohanon and Reid \cite{Bo} characterized the finite
groups whose subgroup graph is planar.
Lucchini \cite{Lu} studied the genus of the subgroup graph of a group. Recently, Lucchini \cite{Lu26} showed the subgroup graph of a finite group $G$ is regular if and only if $G$ is cyclic with square-free order.

Let $C(G)$ denote the set of all cyclic subgroups of $G$.
Following the definition of $\mathcal{L}(G)$,
T\u arn\u auceanu \cite{Ta} introduced the cyclic subgroup graph of $G$ as follows.
The {\it cyclic subgroup graph} of $G$, denoted by $\mathcal{C}(G)$, is the Hasse diagram
of the poset $(C(G),\le)$, viewed as a simple, undirected graph. Namely, $V(\mathcal{C}(G))=C(G)$, and two distinct vertices $H_1,H_2\in C(G)$ are adjacent
if and only if either $H_1\le H_2$ and
$H_1<K<H_2$ for no cyclic subgroup $K\in C(G)$, or $H_2\le H_1$ and
$H_2<J<H_1$ for no cyclic subgroup $J\in C(G)$.
T\u arn\u auceanu \cite{Ta} showed that among finite nilpotent groups of a
given order or finite groups of a given odd order, the cyclic group of that
order has the minimum number of edges in its cyclic subgroup graph.
Fasol\u a \cite{Fa} provided explicit expression for the number of edges of $\mathcal{C}(G)$ if $G$ is an elementary abelian $p$-group. In particular, the following conjecture was posed in \cite{Ta}.

\begin{con}\label{con}
Among all finite groups of any given order, the cyclic group of that order has the minimum number of edges in its cyclic subgroup graph.
\end{con}

In this paper, we gives an affirmative answer to  Conjecture~\ref{con}. We also classify all finite groups $G$ whose cyclic subgroup graph has the same number of edges as the cyclic subgroup graph of a cyclic group of order $|G|$.
\section{Preliminary results}
All groups considered in this paper are finite.
Throughout the paper, we use $G$ to denote a finite group and use $e$ to denote its identity element.
Let $g\in G$. Then $\langle g\rangle$ denotes the cyclic subgroup generated by $g$, and $o(g)$ denotes the order of $g$. Also, $g$ is called an {\it involution} if $o(g)=2$.
As usual, the cyclic group of order $n$ is denoted by
$\mathbb{Z}_n$.
Furthermore, let $A_n$ denote the alternating group on $n$ objects.
Let \(X\) be a subset of \(G\). The {\it centralizer} of \(X\) in \(G\), defined by
\[
C_G(X)=\{g\in G\mid gx=xg\text{ for every }x\in X\},
\]
is a subgroup of $G$.
The {\it normalizer} of \(X\) in \(G\) is also a subgroup of $G$, that is,
\[
N_G(X)=\{g\in G\mid gXg^{-1}=X\}.
\]
Also, let \(\operatorname{Syl}_2(G)\) denote the set of all Sylow \(2\)-subgroups of \(G\).

Recall that $C(G)$ is the set of all cyclic subgroups of $G$, and $\mathcal{C}(G)$ is the cyclic subgroup graph of $G$.
For convenience, we write
$$
c(G)=|C(G)|,~~e(G)=|E(\mathcal{C}(G))|,~~E(n)=|E(\mathcal{C}(\mathbb{Z}_n))|,
$$
where $\mathbb{Z}_n$ is the cyclic group of order $n$.
For a positive integer \(d\), let \(\omega(d)\) denote the number of distinct prime factors of \(d\), \(\tau(d)\) the number of its all positive divisors, and \(\varphi(d)\) the value of Euler's totient function at \(d\).
Note that \(\omega(1)=0\) and \(\varphi(1)=1\).
For positive integer \(d\), write
$$
h(d)=\frac{\omega(d)}{\varphi(d)},~~
W(d)=E(d)+\tau(d).
$$

In the following, we will prove some preliminary results.
If $\{A,B\}\in E(\mathcal{C}(G))$ with $A\le B$, then we call that $B$ is a {\it larger endpoint} of the edge $\{A,B\}$.

\begin{lemma}\label{lem-1}
Let $G$ be a finite group. Then
\begin{equation}\label{eq:weight}
 e(G)=\sum_{B\in C(G)}\omega(|B|)
      =\sum_{x\in G}h(o(x)),\quad
 c(G)=\sum_{x\in G}\frac{1}{\varphi(o(x))}.
\end{equation}
\end{lemma}
\proof
Let \(B\in C(G)\). The neighbors of \(B\) that are properly contained in \(B\) are precisely its maximal proper subgroups. Since \(B\) is cyclic, it has exactly one subgroup of index \(p\) for each prime \(p\mid |B|\), and these are all its maximal proper subgroups. Counting each edge at its larger endpoint, and by \cite[Lemma 2.2]{Ta}, we have
\[
e(G)=\sum_{B\in C(G)}\omega(|B|)=\sum_{x\in G}h(o(x)).
\]
Note that every element of \(G\) generates a unique cyclic subgroup, and each \(B\in C(G)\) has exactly \(\varphi(|B|)\) generators, all of order \(|B|\). It follows that
$$
\sum_{x\in G}\frac{1}{\varphi(o(x))}
=\sum_{B\in C(G)}1
=c(G),
$$
as desired.
$\qed$

Let $e_{2'}(G)$ denote the number of edges of \(\mathcal C(G)\) whose larger endpoint has odd order. That is,
$e_{2'}(G)$ is the number of edges $\{A,B\}$ with $A<B$ and odd $|B|$. By Lemma~\ref{lem-1}, we see that
\begin{equation}\label{eq-q}
e_{2'}(G)
=\sum_{\substack{B\in C(G),~|B|\text{ is odd}}}\omega(|B|)
=\sum_{\substack{x\in G,~o(x)\text{ is odd}}}h(o(x)).
\end{equation}

\begin{lemma}\label{lem-2}
Given a positive integer $n$, we have
\begin{equation}\label{eq:div}
 E(n)=\sum_{d\mid n}\omega(d),\qquad
 W(n)=\sum_{d\mid n}\bigl(1+\omega(d)\bigr).
\end{equation}
In particular, $W(1)=1$, and $E(n)=0$ if and only if $n=1$.
\end{lemma}
\proof
Note that \(\mathbb Z_n\) has exactly one subgroup of order \(d\) for each \(d\mid n\). Hence Lemma~\ref{lem-1} gives
\[
E(n)=e(\mathbb Z_n)=\sum_{d\mid n}\omega(d).
\]
Also, \(\tau(n)=\sum_{d\mid n}1\) yields
\[
W(n)=E(n)+\tau(n)=\sum_{d\mid n}\bigl(1+\omega(d)\bigr),
\]
as desired.
$\qed$

\begin{lemma}\label{lem-3}
Let $n=\prod_{i=1}^t p_i^{a_i}$ be a positive integer, where \(p_1,\ldots,p_t\) are distinct primes and each \(a_i\ge 1\). Then
\begin{itemize}
  \item[\rm (a)] $E(n)=\sum_{i=1}^{t}a_i\prod_{j\ne i}(a_j+1)=\tau(n)\sum_{i=1}^{t}\frac{a_i}{a_i+1}$, where $\tau(n)=\prod_{i=1}^t(a_i+1)$.
  \item[\rm (b)] If $p$ is a prime, $s$ is a non-negative integer, and $u$ is a positive integer with $p\nmid u$, then $\tau(p^su)=(s+1)\tau(u)$ and
      \begin{equation}\label{eq-spec}
        E(p^su)=E(u)+sW(u),~~
 W(p^su)=(s+1)W(u)+s\tau(u).
      \end{equation}
\end{itemize}
\end{lemma}
\proof
(a) For each \(i\), there are exactly \(a_i\prod_{j\ne i}(a_j+1)\) divisors of \(n\) that are divisible by \(p_i\). Thus, counting the pairs \((d,p_i)\) with \(p_i\mid d\mid n\) gives the required result.

(b) It can be verified by conventional methods that $\tau(p^su)=(s+1)\tau(u)$. We only prove \eqref{eq-spec}.
For each \(d\mid u\) and \(j\ge1\), \(p\) contributes exactly one additional distinct prime factor to \(p^jd\), so \(\omega(p^jd)=1+\omega(d)\). Now, separating the terms with \(j=0\) in the divisor sum, we conclude that
\[
E(p^su)=\sum_{d\mid u}\omega(d)
  +\sum_{j=1}^{s}\sum_{d\mid u}\bigl(1+\omega(d)\bigr)
=E(u)+sW(u).
\]
Furthermore, by \(W(u)=E(u)+\tau(u)\), we obtain
\[
\begin{aligned}
W(p^su)
&=E(p^su)+\tau(p^su)=E(u)+sW(u)+(s+1)\tau(u)\\
&=(s+1)W(u)+s\tau(u),
\end{aligned}
\]
this implies \eqref{eq-spec}.
$\qed$

\begin{lemma}\label{lem-4}
For any two positive integers $u,v$, we have  that $E(v)\ge\tau(v)-1$ and
\begin{equation}\label{eq:prodbound}
W(uv)\le\tau(u)W(v)+E(u)\tau(v)\le W(u)W(v).
\end{equation}
\end{lemma}
\proof
Since every divisor \(d>1\) of \(v\) has at least one prime factor, it follows that
\[
E(v)=\sum_{\substack{d\mid v\\ d>1}}\omega(d)
\ge \sum_{\substack{d\mid v\\ d>1}}1
=\tau(v)-1.
\]
Now, we claim that every divisor \(d\) of \(uv\) can be written as \(d=ab\) with \(a\mid u\) and \(b\mid v\).
Indeed, take \(a=\gcd(d,u)\) and \(b=d/a\). Then \(b\mid (u/a)v\) and \(\gcd(b,u/a)=1\), so \(b\mid v\).
Thus, this claim is valid. It follows that
the product \(ab\) with \(a\mid u\) and \(b\mid v\) counts  every divisor of \(uv\) at least once.
Note that \(\omega(ab)\le \omega(a)+\omega(b)\).
Now, by \eqref{eq:div}, we obtain
\[
W(uv)
\le \sum_{a\mid u}\sum_{b\mid v}\bigl(1+\omega(ab)\bigr)
\le \sum_{a\mid u}\sum_{b\mid v}\bigl(1+\omega(b)+\omega(a)\bigr).
\]
However,
\[
\begin{aligned}
\sum_{a\mid u}\sum_{b\mid v}\bigl(1+\omega(b)+\omega(a)\bigr)
&=\sum_{a\mid u}\bigl(W(v)+\tau(v)\omega(a)\bigr)\\
&=\tau(u)W(v)+\tau(v)\sum_{a\mid u}\omega(a)\\
&=\tau(u)W(v)+E(u)\tau(v).
\end{aligned}
\]
Now
$
W(u)W(v)-\bigl(\tau(u)W(v)+E(u)\tau(v)\bigr)
=E(u)E(v)\ge 0.
$
This proves \eqref{eq:prodbound}.
$\qed$

\begin{lemma}\label{lem-5}
Let $u,v$ be two odd positive integers with $u\mid v$. Then
$$W(v)/v \le W(u)/u,$$
with equality if and only if
$u=v$ or $(u,v)=(1,3)$.
\end{lemma}
\proof
If $u=v$, then the required result holds. In the following, assume that $u<v$.

Let \(m\) be a positive integer, and let \(p\) be an odd prime. Then \(\tau(p)=2\) and \(E(p)=1\).
It follows from \eqref{eq:prodbound} that
\begin{equation}\label{eq-mupp}
W(pm)\le \tau(p)W(m)+E(p)\tau(m)
=3W(m)-E(m)
\le pW(m).
\end{equation}
Hence, we have
\begin{equation}\label{eq-inq}
W(pm)/(pm)\le W(m)/m.
\end{equation}
Now, write
\begin{equation}\label{eq-inq1}
v/u=p_1\cdots p_r
\end{equation}
as a product of odd primes, allowing repetitions. Applying the inequality \eqref{eq-inq} at each step along
$
u,up_1,\ldots,up_1\cdots p_r=v,
$
we conclude that $W(v)/v \le W(u)/u$, as desired.

If \((u,v)=(1,3)\), then clearly, $W(v)/v=W(u)/u$.
Conversely, we assume that $W(v)/v=W(u)/u$.
By \eqref{eq-inq1}, we have
$v=p_ru'$, where $u'=up_1\cdots p_{r-1}$.
Then \(W(v)=p_rW(u')\), so \eqref{eq-mupp} forces
\[
(p_r-3)W(u')+E(u')=0.
\]
Now, Lemma~\ref{lem-1} implies that $p_r=3$ and $u'=1$.
It follows that \((u,v)=(1,3)\), as desired.
$\qed$

\begin{lemma}\label{lem-6}
Let $d,d'$ be two positive integers with $d\mid d'$. Then
\begin{itemize}
  \item[\rm (a)] If both $d>1$ and $d'$ are odd, then $h(d)\ge h(d')$.
  \item[\rm (b)] If $d$ is even, then $h(d)\ge h(d')$.
  \item[\rm (c)] If $d$ is odd, then $h(2d)-h(d)=\frac{1}{\varphi(d)}$.
\end{itemize}
\end{lemma}
\proof
For any integer \(m>1\) and prime \(p\), by Euler's product formula, it is easy to verify that
\[
\frac{h(pm)}{h(m)}
=
\begin{cases}
\dfrac1p, & p\mid m,\\[6pt]
\dfrac{\omega(m)+1}{(p-1)\omega(m)}, & p\nmid m.
\end{cases}
\]
If \(p\) is odd, then \(p-1\ge2\), so
$
\omega(m)+1\le 2\omega(m)\le(p-1)\omega(m).
$
Thus \(h(pm)\le h(m)\) whenever \(p\mid m\) or \(p\) is odd.

(a) Since \(d'\) is odd, every prime factor of \(d'/d\) is odd. Starting from \(d>1\) and multiplying successively by these prime factors, counted with multiplicity, we will get  \(h(d')\le h(d)\), as desired.

(b) Since \(d\) is even, every intermediate multiple \(m\) of \(d\) is even. It follows that every prime factor $p$ of \(d'/d\) is odd or \(p=2\mid m\). Hence \(h(d')\le h(d)\).

(c) Since \(d\) is odd, we have that  \(\omega(2d)=\omega(d)+1\) and \(\varphi(2d)=\varphi(d)\). Therefore
\[
h(2d)-h(d)
=\frac{\omega(d)+1}{\varphi(d)}-\frac{\omega(d)}{\varphi(d)}
=\frac1{\varphi(d)},
\]
as desired.
$\qed$

\begin{thm}{\rm (\cite{Am})}\label{ma}
Let $G$ be a finite group of order $n$.
Then there is a bijection $f$ from $G$ to $\mathbb{Z}_n$ such that $o(g)\mid o(f(g))$ for every $g\in G$.
\end{thm}

\begin{lemma}\label{lem-8}
Let $G$ be a finite group of order $n=2^am$, where $a\ge 0$ and $m$ is odd. Then $c(G)\ge\tau(n)$ and $e_{2'}(G)\ge E(m)$.  In particular, if
$n$ is odd, then $e(G)\ge E(n)$.
\end{lemma}
\proof
By Theorem~\ref{ma}, there exists a bijection \(f:G\to \mathbb{Z}_n\) such that \(o(x)\mid o(f(x))\) for every \(x\in G\).
Note that \(\varphi(s)\le \varphi(b)\) whenever \(s\mid b\).  \eqref{eq:weight} implies that
\[
c(G)=\sum_{x\in G}\frac{1}{\varphi(o(x))}
\ge \sum_{x\in G}\frac{1}{\varphi(o(f(x)))}
=c(\mathbb{Z}_n)=\tau(n).
\]
Now, let \(H\) be the unique subgroup of \(\mathbb{Z}_n\) of order \(m\), and put \(A=f^{-1}(H)\). For every \(x\in A\), the order \(o(x)\) divides the odd integer \(o(f(x))\), so \(x\) has odd order. Moreover, \(f^{-1}(e')=e\) where $e'$ is the identity of $\mathbb{Z}_n$, since its order divides \(1\). Thus, for every \(x\in A\setminus\{e\}\), Lemma~\ref{lem-6} gives
\begin{equation}\label{eq-xcy}
h(o(x))\ge h(o(f(x))).
\end{equation}
At the identity, both sides equal \(h(1)=0\). Since \(h\) is nonnegative and \(f\) maps \(A\) bijectively onto \(H\), it follows from \eqref{eq-q} and \eqref{eq-xcy} that
\[
e_{2'}(G)
=\sum_{\substack{x\in G,~o(x)\text{ is odd}}}h(o(x))
\ge \sum_{x\in A}h(o(x))
\ge \sum_{y\in H}h(o(y))
=e(H)=E(m).
\]
If \(n\) is odd, then \(m=n\) and every cyclic subgroup of \(G\) has odd order, and so \(e(G)=e_{2'}(G)\ge E(n)\).
$\qed$

\section{Main results}

For positive integer $a$, let
$$
F_a=\langle x,y: x^3=y^{2^a}=e, yxy^{-1}=x^{-1}\rangle.
$$
The following is our main theorem of this paper.

\begin{thm}\label{thm-1}
Let $G$ be a finite group of order $n$. Then $e(G)\ge E(n)$, with equality if and only if $G$ is cyclic,  \(G\cong A_4\), or $G\cong F_a$.
\end{thm}

If $G$ is nilpotent or $n$ is odd, then
T\u arn\u auceanu showed that $e(G)\ge E(n)$, with equality if and only if $G$ is cyclic (see
\cite[Theorem 1.1]{Ta}). Thus, in the following, we will consider even $n$.

Let $G$ be a group of order $n=2^am$, where $a\ge 1$ is an integer and $m$ is an odd integer.
Take $P$ in \(\operatorname{Syl}_2(G)\). For any cyclic subgroup $D$ of $P$, write $K_D=C_J(D)$. The next result will be used to prove our main theorem.

\begin{prop}\label{prop-1}
Suppose that $G$ has a normal subgroup $J$ of order $m$. Then
\begin{equation}\label{eq:hall}
 e(G)=e(J)+\sum_{\substack{D\in C(P),~D\ne1}}
       \frac{m}{|K_D|}\bigl(e(K_D)+c(K_D)\bigr),
\end{equation}
where \begin{equation}\label{eq:hall-term}
 \frac{m}{|K_D|}\bigl(e(K_D)+c(K_D)\bigr)
 \ge\frac{m}{|K_D|}W(|K_D|)\ge W(m).
\end{equation}
In particular, we have $e(G)\ge E(n)$.
\end{prop}
\proof
Note that \(G=JP\) and \(J\cap P=1\). The quotient group \(G/J\) is a \(2\)-group, so every subgroup of \(G\) of odd order lies in \(J\). By \eqref{eq-q}, the cyclic subgroups of odd order contribute exactly \(e(J)\) to the edge count \(e(G)\).

Now, fix a nontrivial \(D\in C(P)\). It is easy to see that the cyclic subgroups of \(G\) with Sylow \(2\)-subgroup \(D\) are precisely the direct products \(D\times A\), where \(A\in C(K_D)\). Indeed, the unique subgroup of odd index and \(2\)-power order in such a cyclic group is \(D\), and its odd-order part \(A\) lies in \(J\) and centralizes \(D\). On the other hand, every \(A\in C(K_D)\) commutes with \(D\), so \(DA\) is cyclic because \(D\) and \(A\) are cyclic of coprime orders.
Now, note that \(\omega(|DA|)=1+\omega(|A|)\). The total contribution for this fixed \(D\) is
\[
\sum_{A\in C(K_D)}\bigl(1+\omega(|A|)\bigr)=c(K_D)+e(K_D).
\]

It remains to count the \(J\)-conjugates of \(D\). By Sylow's theorems and \(G=JP\), every Sylow \(2\)-subgroup of \(G\) has the form \(jPj^{-1}\) for some \(j\in J\). Hence every cyclic \(2\)-subgroup of \(G\) is \(J\)-conjugate to a subgroup of \(P\). Moreover, if \(jDj^{-1}\le P\), then \(d\) and \(jdj^{-1}\) lie in \(P\) and have the same image in \(G/J\) for every \(d\in D\). The quotient map is injective on \(P\), so \(jdj^{-1}=d\). Thus each \(J\)-conjugacy class meets \(C(P)\) exactly once, and \(N_J(D)=C_J(D)=K_D\).

Consequently, \(D\) has exactly \([J:K_D]=m/|K_D|\) conjugates under \(J\), each giving the same contribution. Adding the odd-order contribution yields
\[
e(G)=e(J)+\sum_{\substack{D\in C(P),~D\ne1}}
\frac{m}{|K_D|}\bigl(e(K_D)+c(K_D)\bigr),
\]
so \eqref{eq:hall} holds.

Now, by Lemma~\ref{lem-8}, we have $e(J)\ge E(m)$.
Moreover, Lemma~\ref{lem-8} also yields
\[
 e(K_D)+c(K_D)\ge E(|K_D|)+\tau(|K_D|)=W(|K_D|).
\]
Thus, the first inequality in \eqref{eq:hall-term} holds.
Since $|K_D|\mid m$, Lemma~\ref{lem-5} implies that the second  inequality in \eqref{eq:hall-term} holds. Thus,  \eqref{eq:hall-term} is valid.

Finally, applying $e(J)\ge E(m)$ and \eqref{eq:hall-term} to \eqref{eq:hall}, we have
$$
e(G)\ge E(m)+(c(P)-1)W(m).
$$
By Lemma~\ref{lem-8}, we deduce $c(P)\ge \tau(2^a)=a+1$.
It follows that
$
e(G)\ge E(m)+aW(m),
$
and so from Lemma~\ref{lem-3}(b), we conclude that $E(n)=E(m)+aW(m)$. This forces $e(G)\ge E(n)$, as desired.
$\qed$

In the following, we consider the case for cyclic $P$.

\begin{prop}\label{prop1}
Suppose that $P$ is cyclic. Then $e(G)\ge E(n)$, with equality if and only if either $G$ is cyclic or $G\cong F_a$.
\end{prop}
\proof
Set \(N=N_G(P)\) and \(C=C_G(P)\). Since \(P\) is abelian, \(P\le C\le N\le G\). Hence \([N:C]\) divides \([G:P]=m\).
Thus, by ``N/C" theorem, we see that \(N/C\) embeds in \(\operatorname{Aut}(P)\). It follows that
\[
[N:C]\mid |\operatorname{Aut}(P)|=\varphi(2^a)=2^{a-1},
\]
and so \(N=C\). As a result, \(P\le Z(N_G(P))\).
It follows from Burnside's normal \(p\)-complement theorem (cf. \cite[Theorem~7.2.1]{Ku}) that $G$ has a normal \(2\)-complement, say \(J\).
Thus, Proposition~\ref{prop-1}, Lemma~\ref{lem-3}, and
\cite[Theorem~1.1]{Ta} mean
\begin{equation}\label{eq-prop-2-n1}
e(G)\ge e(J)+aW(m)\ge E(m)+aW(m)=E(2^am)=E(n).
\end{equation}

Now, suppose that \(e(G)=E(n)\). Then \(e(J)=E(m)\) by \eqref{eq-prop-2-n1}, and it follows from
\cite[Theorem~1.1]{Ta} that $J$ is cyclic.
Moreover, by Proposition~\ref{prop-1},
for \(e(G)\), every subgroup \(D\le P\) of order greater than one contributes exactly \(W(m)\). In particular, taking \(D=P\) and writing \(k=|C_J(P)|\), we obtain
\begin{equation}\label{eq-prop-2-n2}
W(m)
=\frac{m}{k}\bigl(e(C_J(P))+c(C_J(P))\bigr)
\ge \frac{m}{k}W(k)
\ge W(m).
\end{equation}
Thus \(W(k)/k=W(m)/m\). Since \(k\mid m\) and both are odd, Lemma~\ref{lem-5} gives either \(k=m\) or \((k,m)=(1,3)\).

\medskip
\noindent {\bf Case 1.} \(k=m\).
\medskip

Then \(C_J(P)=J\), so \(P\) centralizes \(J\). Since \(G=JP\) and \(J\cap P=\{e\}\), we obtain
\[
G=J\times P\cong \mathbb Z_m\times\mathbb Z_{2^a}\cong \mathbb Z_n,
\]
as desired.

\medskip
\noindent {\bf Case 2.} \((k,m)=(1,3)\).
\medskip

Then \(J=\langle x\rangle\cong C_3\). Since \(|C_J(P)|=1\), the conjugation action of \(P=\langle y\rangle\) on \(J\) is nontrivial. Hence \(yxy^{-1}=x^{-1}\). As \(G=J\rtimes P\), we have \(G\cong F_a\).

Conversely, if $G$ is cyclic, then Lemmas~\ref{lem-1} and \ref{lem-2} imply $e(G)=E(n)$, as desired.
In the following, assume that \(G\cong F_a\). Then \(J\cong C_3\), so each \(K_D\) is either \(\{e\}\) or \(J\). In both cases \(K_D\) is cyclic. Note that \(W(1)=1\) and  \(W(3)=3\). Thus
\[
\frac{3}{|K_D|}(e(K_D)+c(K_D))=\frac{3}{|K_D|}W(|K_D|)=3.
\]
Now combining $J\unlhd G$, Lemma~\ref{lem-3},  and Proposition~\ref{prop-1}, we deduce that
\[
e(F_a)=E(3)+3a=E(3)+aW(3)=E(2^a\cdot3),
\]
as wanted.
$\qed$

Next, we consider the case for noncyclic $P$.

\begin{prop}\label{prop2}
Suppose that \(P\) is noncyclic. Then
$
e(G)\ge E(n),
$
with equality if and only if \(G\cong A_4\).
\end{prop}
\proof
Since \(P\) is noncyclic, \(a\ge2\).
By Theorem~\ref{ma}, there exists a bijection \(f:G\to \mathbb{Z}_n\), so that \(o(x)\mid o(f(x))\) for every \(x\in G\).

Let \(1<s\mid t\). By (a) and (b) of Lemma~\ref{lem-6}, \(h(s)\ge h(t)\) whenever \(t\) is odd or \(s\) is even. Next, suppose that \(s\) is odd and \(t=2^j u\), where \(u>1\) is odd and \(j\ge1\). Then \(s\mid u\), so \(h(s)\ge h(u)\).
By Lemma~\ref{lem-6}(c), we have
\[
h(t)=h(2^j u)=\frac{\omega(2u)}{\varphi(2^j u)}=\frac{h(2u)}{2^{j-1}}
=\frac{1}{2^{j-1}}\left(h(u)+\frac1{\varphi(u)}\right).
\]
Since \(u>1\), we have \(1/\varphi(u)\le h(u)\). Thus \(h(s)\ge h(t)\) if \(j\ge2\). The only possible exception occurs when \(t=2u\) and \(s\) is odd, in which case
\begin{equation}\label{p2-eq-1}
h(s)-h(2u)\ge h(u)-h(2u)=-\frac1{\varphi(u)}.
\end{equation}

\medskip
\noindent {\bf Case 1.} \(a\ge3\).
\medskip

By Lemma~\ref{lem-1}, we see that
\[
e(G)-E(n)=\sum_{x\in G}\bigl(h(o(x))-h(o(f(x)))\bigr).
\]
By \eqref{p2-eq-1}, a negative summand can occur only when \(o(f(x))=2u\) for some divisor \(u>1\) of \(m\). For each such \(u\), there are exactly \(\varphi(2u)=\varphi(u)\) possible images, so their combined contribution is at least \(-1\). Hence all negative summands together contribute at least \(-(\tau(m)-1)\).

Now consider an image $f(x)$ of order \(2^a u\), where \(u\mid m\). Since \(P\) is noncyclic, no element of \(G\) has order divisible by \(2^a\). Thus \(o(x)\mid 2^{a-1}u\). Since \(4\mid 2^{a-1}u\), we deduce
\[
h(o(x))\ge h(2^{a-1}u)=2h(2^a u).
\]
Note that $h(o(x))-h(o(f(x)))\ge h(2^a u)$.
By Lemma~\ref{lem-2},
the contribution to \(e(G)-E(n)\) from all such images is at least
\[
\sum_{u\mid m}\varphi(2^a u)h(2^a u)
=\sum_{u\mid m}(1+\omega(u))=W(m).
\]
Consequently,
\[
e(G)-E(n)\ge W(m)-(\tau(m)-1)=E(m)+1>0. \tag{2}
\]

\medskip
\noindent {\bf Case 2.} \(a=2\).
\medskip

Then \(P\cong \mathbb{Z}_2\times \mathbb{Z}_2\).
Let \(r\) be the number of all involutions of \(G\), let \(b\) be the number of all cyclic subgroups of even order, and let \(d_x\) denote the odd part of \(o(x)\). Note that every element $x$ having even order has order \(2d_x\). By Lemma~\ref{lem-6}(c), each such element contributes \(h(d_x)+1/\varphi(d_x)\) to $e(G)$. Since a cyclic subgroup of order \(2d\), with \(d\) odd, has \(\varphi(d)\) generators, it follows from \eqref{eq:weight} that
\begin{equation}\label{p2-eq-2}
e(G)=\sum_{x\in G}h(d_x)+b.
\end{equation}
Since \(d_x\mid d_{f(x)}\), Lemma~\ref{lem-6}(a) gives \(h(d_x)\ge h(d_{f(x)})\) whenever \(d_x>1\). Note that there are \(r+1\) elements in \(G\) with \(d_x=1\), and exactly four of them map to the subgroup \(\mathbb{Z}_4\le \mathbb{Z}_{4m}\) by $f$. Note that for any odd \(d>1\) and prime \(p\mid d\), Lemma~\ref{lem-6}(a) implies \(h(d)\le h(p)=1/(p-1)\le1/2\). As \(\mathbb{Z}_{4m}\cong \mathbb{Z}_4\times \mathbb{Z}_m\), we infer
\begin{equation}\label{p2-eq-3}
\sum_{y\in C_{4m}}h(d_y)
=4\sum_{z\in C_m}h(o(z))
=4E(m).
\end{equation}
Thus, \eqref{p2-eq-2} and \eqref{p2-eq-3} yield
\begin{equation}\label{p2-eq-4}
e(G)\ge 4E(m)+b-\frac{r-3}{2}.
\end{equation}
To bound \(b\), fix an involution \(t\in G\). A Sylow \(2\)-subgroup containing \(t\) is abelian and hence lies in \(H:=C_G(t)\). Now, set
\[
|C_G(t)|=4k,\qquad q=[G:C_G(t)]=m/k.
\]
The even-order cyclic subgroups containing \(t\) are precisely the products \(\langle t\rangle\times A\), where \(A\) is an odd-order cyclic subgroup of \(C_G(t)\). There are at least \(\tau(k)\) choices for \(A\). Indeed, under Amiri's bijection $f_H$: \(C_G(t)\to \mathbb{Z}_{4k}\), the preimage of each \(y\in \mathbb{Z}_k\) has odd order dividing \(o(y)\). For each divisor \(d\mid k\), \(\mathbb{Z}_k\) contains exactly \(\varphi(d)\) elements of order \(d\). Each of their preimages \(x\) satisfies \(o(x)\mid d\), so \(1/\varphi(o(x))\ge 1/\varphi(d)\). Thus the sum over these \(\varphi(d)\) preimages is at least \(1\). Summing over all divisors of \(k\), we obtain
\[
\sum_{x\in f_H^{-1}(\mathbb{Z}_k)}\frac{1}{\varphi(o(x))}
\ge \sum_{d\mid k}1
=\tau(k)=c(\mathbb{Z}_k).
\]

Each of the \(q\) conjugates of \(t\) therefore belongs to at least \(\tau(k)\) cyclic subgroups of even order. These families are disjoint because each such subgroup contains a unique involution. Each of the remaining \(r-q\) involutions generates a further subgroup of order \(2\). As a result, we deduce
\begin{equation}\label{p2-eq-5}
b\ge q\tau(k)+(r-q).
\end{equation}
Since \(q\) is odd, \(\tau(q)\le(q+1)/2\). Together with \(\tau(m)\le\tau(q)\tau(k)\), this gives
\begin{equation}\label{p2-eq-6}
q\tau(k)-\tau(m)
\ge \bigl(q-\tau(q)\bigr)\tau(k)
\ge \frac{q-1}{2}.
\end{equation}
Combining \eqref{eq-spec}, \eqref{p2-eq-4}, \eqref{p2-eq-5}, \eqref{p2-eq-6} and Lemma~\ref{lem-4}, we obtain
\begin{equation}\label{p2-eq-7}
e(G)
\ge 4E(m)+\tau(m)+1+\frac{r-q}{2}
\ge 3E(m)+2\tau(m)
=E(4m).
\end{equation}

Now, we consider the conditions for \(e(G)=E(n)\).
Assume that \(e(G)=E(n)\). Then we must have \(a=2\).
Thus, Case 2 occurs.
As a result,
\eqref{p2-eq-7} forces \(r=q\), so all involutions are conjugate. Since \(P\) contains three involutions, \(q=r\ge3\). Equality throughout \eqref{p2-eq-6} then gives
\[
\tau(k)=1,\qquad \tau(q)=\frac{q+1}{2}.
\]
It follows that \(k=1\). If \(q\ge5\), the odd integer \(q-2\) does not divide \(q\), so \(\tau(q)<(q+1)/2\), which is impossible. As a consequence, \(q=3\), and so \(|G|=12\).

The three involutions of \(G\) are exactly the three nonidentity elements of \(P\), so \(P\) is normal. Since they are conjugate and \(P\) is abelian, a Sylow \(3\)-subgroup permutes them transitively. Thus \(G\) is the semidirect product \((\mathbb{Z}_2\times \mathbb{Z}_2)\rtimes \mathbb{Z}_3\) in which a generator of \(\mathbb{Z}_3\) cycles the three involutions. Namely, $G$ is isomorphic to \(A_4\).

Conversely, \(A_4\) has three cyclic subgroups of order \(2\) and four cyclic subgroups of order \(3\). Therefore
$e(A_4)=3+4=7=E(12)$, as desired.
$\qed$

Combining Propositions~\ref{prop1} and \ref{prop2}, and
\cite[Theorem 1.1]{Ta}, we complete the proof of Theorem~\ref{thm-1}.

\section*{Conflict of interest}

The authors state no conflict of interest.
\section*{Acknowledgments}
This work was supported by the National Natural Science Foundation of China (Grant No. 12326333).

\end{document}